\documentclass[11pt, a4paper, UKenglish]{article}

\usepackage[UKenglish]{babel}
\usepackage[dvipsnames]{xcolor}

\usepackage{amssymb}
\usepackage{amsmath}
\usepackage{dsfont}
\usepackage{tensor}

\usepackage{mathtools}

\usepackage{setspace}

\usepackage{graphicx}
\usepackage{subcaption}
\usepackage{float} 

\usepackage{algorithm}
\usepackage{algpseudocode}

\usepackage[utf8]{inputenc}

\usepackage{tikz}
\usetikzlibrary{positioning, arrows.meta}

\usepackage{epstopdf}

\usepackage[amsmath,thmmarks,standard]{ntheorem}
\theoremstyle{break}
\newtheorem{defi}{Definition}[section]
\newtheorem{thm}[defi]{Theorem}
\newtheorem{prop}[defi]{Proposition}
\newtheorem{lem}[defi]{Lemma}
\theoremstyle{nonumberbreak}

\theoremstyle{nonumberbreak}
\theorembodyfont{\upshape}
\newtheorem{bem}[defi]{Remark}

\usepackage[nottoc]{tocbibind}

\usepackage{csquotes}
\usepackage{enumitem}

\usepackage{abstract}

\newcommand{\dom}{\Omega}
\newcommand{\bddom}{\partial\dom}

\newcommand{\wz}{\omega_z}
\newcommand{\Ltwo}{L^2(\dom)}
\newcommand{\Ltwosymtensor}{[\Ltwo]^{2\times 2}_{\operatorname{sym}}}
\newcommand{\HtwoO}{H^2_0(\dom)}
\newcommand{\HoneO}{H^1_0(\dom)}
\newcommand{\Htwo}{H^2(\dom)}
\newcommand{\Hmintwo}{H^{-2}(\dom)}
\newcommand{\HtwoOwz}{H^2_0(\omega_z)}
\newcommand{\R}{\mathbb{R}}
\newcommand{\Eh}{\mathcal{E}_h}
\newcommand{\Ehint}{\mathcal{E}_h^i}
\newcommand{\Ehb}{\mathcal{E}_h^b}
\newcommand{\Th}{\mathcal{T}_h}
\newcommand{\Vh}{\mathcal{V}_h}
\newcommand{\Vhint}{\mathcal{V}_h^i}
\newcommand{\Vhb}{\mathcal{V}_h^b}

\newcommand{\divv}{\operatorname{div}}
\newcommand{\divdiv}{\operatorname{div\,div}}

\newcommand{\sigmaheq}{\sigma_h^{\operatorname{eq}}}

\newcommand{\uconf}{u^{\operatorname{conf}}_h}
\newcommand{\uh}{u_h}
\newcommand{\esteq}{\eta^{\operatorname{eq}}}
\newcommand{\estosc}{\eta^{\operatorname{osc}}}
\newcommand{\estnonconf}{\eta^{\operatorname{nonconf}}}
\newcommand{\estjump}{\eta^{\operatorname{jump}}}
\newcommand{\estres}{\eta_{\operatorname{res}}}

\newcommand{\sumTh}{\sum_{T\in\Th}}
\newcommand{\sumEh}{\sum_{E\in\Eh}}
\newcommand{\sumEhint}{\sum_{E\in\Ehint}}

\newcommand{\dx}{\mathrm{d}x}
\newcommand{\ds}{\mathrm{d}s}
\newcommand{\vertiii}[1]{{\left\vert\kern-0.25ex\left\vert\kern-0.25ex\left\vert #1 
    \right\vert\kern-0.25ex\right\vert\kern-0.25ex\right\vert}}
\usepackage[a4paper]{geometry}

\title{An equilibrated a posteriori error estimator for the biharmonic eigenvalue problem}
\date{}
\author{{Joscha Gedicke\thanks{Institut f\"ur Numerische Simulation, Universit\"at Bonn, 53115 Bonn (gedicke@ins.uni-bonn.de)}\; and  Stephanie Zacharias\thanks{Institut f\"ur Numerische Simulation, Universit\"at Bonn, 53115 Bonn (zacharia@ins.uni-bonn.de)} \thanks{The authors gratefully acknowledge the granted access to the Bonna cluster hosted by the University of Bonn.}
}}

\begin{document}
\numberwithin{equation}{section}
\maketitle
\begin{abstract}
We consider the equilibrated a posteriori error estimator by [Braess, Pechstein and Sch\"oberl 2020] for the biharmonic eigenvalue problem. We prove the reliability and efficiency of the estimator for the approximate eigenfunctions and that the squared estimator bounds the eigenvalue error up to a consistency error. We investigate the efficiency for the eigenvalue error and the dependence on the polynomial degree in several numerical experiments.\\ \\

\end{abstract}
\section{Introduction}\label{section:1}
We consider two biharmonic eigenvalue problems of the form\
\begin{equation*}
    \Delta^2u = \begin{cases}
    \lambda u \quad &\text{\emph{plate vibration}}\\
    -\lambda \Delta u\quad &\text{\emph{plate buckling}}
    \end{cases}\quad \text{in } \Omega \subset \mathbb{R}^2,
\end{equation*}
with clamped boundary conditions $ u = \frac{\partial u}{\partial n} = 0 $ on $\partial\Omega$,
where $\dom$ is a bounded, open polygonal Lipschitz domain and $\lambda \in \R_+$.  Here $\frac{\partial u}{\partial n}$ and $\Delta$ denote the outward normal derivative on $\bddom$ and the scalar-valued Laplacian, respectively. These problems find application in the Kirchhoff-Love theory of plates and play an important role in physical sciences and mechanical engineering. Thus solving these eigenvalue problems with traditional finite element methods was the subject of extensive research in the past, see \cite{BabuskaOsborn1991}, \cite{Boffi2010} and the references therein.\\
For the biharmonic operator the use of discontinuous Galerkin methods was first proposed by Baker \cite{Baker1977} and in the last two decades a new class of Galerkin methods, called $C^0$ interior penalty methods, has proved to be promising (see Engel et al. \cite{EngelGarikipatiHughesLarson2002} and Brenner \cite{Brenner2012}). Using $C^0$ finite element spaces with added penalty terms to penalize the derivative jumps, $C^0$ interior penalty methods avoid the need for expensive $C^1$ finite elements, which are tedious to implement.\\
A residual a posteriori error estimator for the quadratic $C^0$ interior penalty method for the biharmonic problem was developed by Brenner, Gudi and Sung in \cite{BrennerGudiSung2010}. With this estimator, the adaptive $C^0$ interior penalty method for the biharmonic problem was proven to converge in Fraunholz, Hoppe and Peter \cite{FraunholzHoppePeter2015}. Moreover, the estimator was proven to be reliable and efficient for eigenvalue problems in \cite{HaoYidu}.\\
For second order elliptic boundary value problems a posteriori error estimators based on the two-energies principle or hypercircle method \cite{PragerSynge1947} are well established.
First being proposed by Braess and Sch\"oberl \cite{BraessSchoberl2008} and shown to be robust in the polynomial degree by Braess, Pillwein and Sch\"oberl \cite{BraessPillweinSchoberl2009}, these equilibration-based estimators were put in a unified setting by Ern and Vohral\'{i}k \cite{ErnVohralik2015}.\\
For the biharmonic problem, an equilibrated a posteriori error estimator 
was developed for fully discontinuous methods by Braess, Hoppe and Linsenmann \cite{BraessHoppeLinsenmann2018}. It is based on the three field formulation of the biharmonic problem.\\\\
Another equilibrated a posteriori error estimator for the biharmonic problem was proposed for the $C^0$ interior penalty method by  Braess, Pechstein and Schöberl in \cite{BraessPechsteinSchoberl2020}. Here, the main part of the discretization error is evaluated using an equilibrated tensor $\sigma_h^{\text{eq}}$ of bending moments, which satisfies the equilibration property
\[\divdiv \sigma_h^{\text{eq}} = f_h.\]
It is chosen from the well-known Hellan-Herrmann-Johnson space (see \cite{Comodi1989}, \cite{ArnoldBrezzi1985}) and can be computed by a postprocessing that uses only local procedures.\\
We prove that this equilibrated estimator is reliable and efficient for both eigenvalue problems. Additionally, we conduct numerical experiments that suggest that this estimator is not only more efficient, but also more robust in the polynomial degree than the residual error estimator by Brenner, Gudi and Sung \cite{BrennerGudiSung2010}.\\\\
The outline of the paper is as follows. In Section~\ref{section:2} we list some basic notation and introduce the two-energies principle in Section~\ref{section:3}. Then in Section~\ref{section:4} we recall the definition of the $C^0$ interior penalty method for the biharmonic eigenvalue problem. We recall the construction of the equilibrated moment tensor $\sigmaheq$ and the nonconforming estimator part in Section~\ref{section:5} and define the equilibrated estimator in its entirety in Section~\ref{section:6}. We prove reliability, global efficiency and that the squared estimator bounds the eigenvalue error up to a consistency error in Section~\ref{section:7}. Numerical results in Section~\ref{section:8} verify the theoretical results and show how the estimator performs in an adaptive $h$-refinement algorithm. Moreover we investigate the dependency on the polynomial degree.

\section{Preliminary and notations}\label{section:2}
Let $\dom\subset \R^2$ be a bounded, open polygonal Lipschitz domain and let $D \subseteq \dom$. We make use of the standard notation from Lebesgue and Sobolev space theory, where for a real number $s \in \R$, $H^s(D)$ denotes the fractional order Sobolev space. The $L^2$-inner product and the corresponding $L^2$-norm are denoted by $(\cdot,\cdot)_{0,D}$ and $ \|\cdot\|_{0,D}^2$, respectively. By $\langle \cdot, \cdot \rangle$ we denote the duality product of a function in $H^{-2}(D)$ with a function in $H^2_0(D)$ and by $\| \cdot \|_{-2,D}$ the dual norm in $H^{-2}(D)$. The space of polynomials of degree $\leq p$ on $D$ is referred to as $P^p(D)$ and the set of symmetric $2\times 2$ tensors with components in $L^2(D)$ is described by  $[L^2(D)]^{2\times 2}_{\operatorname{sym}}$.\\ \\
The weak formulation of the biharmonic eigenvalue problem reads:\\
Find $(u,\lambda)\in \HtwoO\times \R_+$ such that $u\not\equiv 0$ and 
\begin{equation}
\label{weak_form}
    a(u,v) = \lambda b(u,v) \qquad \text{for all } \;v\in \HtwoO,
\end{equation}
where
\begin{equation*}
a(u,v) \coloneqq \int_{\dom} D^2u : D^2v\; \dx.
\end{equation*} 
By $ D^2u : D^2v \coloneqq \sum_{i,j = 1}^{2}\frac{\partial^2 u}{\partial x_i\partial x_j}\frac{\partial^2v}{\partial x_i\partial x_j}$ we denote the Frobenius inner product of the Hessian matrices $D^2u$ and $D^2v$ of $u$ and $v$, respectively. Here the bilinear form $b(\cdot,\cdot)$ is defined via
\begin{equation}
\label{b}
 b(u,v) = \begin{cases}
(u,v)_{0,\dom}  & \qquad \text{for \emph{plate vibration},}\\
(\nabla u, \nabla v)_{0,\dom}& \qquad \text{for \emph{plate buckling}.}
\end{cases}
\end{equation}
It induces a norm, $\|\cdot\|_b$ on $\Ltwo$ for plate vibration and on $\HoneO$ for plate buckling.\\ \\
Let $\Th$ be a regular simplicial triangulation of $\dom$  with triangles $T\in\Th$, where $\Ehint$ and $\Vhint$ denote its sets of interior edges and vertices. Moreover we write  $\Eh^b$ and $\Vhb$ for the sets of boundary edges and vertices of $\Th$, respectively. Then the sets of all edges and vertices are described by $\Eh = \Ehint \cup \Ehb$ and  $\Vh = \Vhint \cup \Vhb$. We call $h_T $ the diameter of an element $T\in \Th$ and define $h = \max\{h_T: T\in \Th\}$. Given an edge $E \in \Eh$ we denote its length by $h_E$, its unit normal by $n_E$ and its unit tangent by $t_E$, i.e.\ for $n_E = (n_1, n_2)^T\in \R^2$ we set $t_E = (-n_2, n_1)^T\in\R^2$.

\noindent Consider an edge $E \in \Eh$. For an inner edge $E\in\Ehint$ there are two triangles $T_1,T_2 \in \Th$ such that $E \subseteq \partial T_1 \cap \partial T_2$. We define the unit normal $n_E $ of $E$ as pointing from $T_2$ to $T_1$. In case $E \in \Ehb$ is a boundary edge with an element $T \in \Th$ such that $E \subseteq \partial T \cap \partial\dom$, $n_E$ denotes the outward unit normal of $T$.\\  
In the discrete setting
\[H^s(\dom, \Th)= \{v\in H^1_0(\dom): \; v_T = v\vert_T \in H^s (T) \;\;\text{for all }\; T\in \Th\}\]
denotes the piecewise Sobolev space.
\noindent For $v \in H^2(\dom,\Th)$ and $w \in H^3(\dom,\Th)$ we define the normal  derivative of $v$ and second order derivative of $w$ on $E$ via
\[\frac{\partial v}{\partial n_E} = \nabla v \cdot n_E\quad\text{and}\quad \frac{\partial^2 w}{\partial n_E^2} = n_E \cdot (D^2 w) \; n_E.\]
The jump and the mean of the normal derivative of $v$ on $E$ are defined by
\[\left[\frac{\partial v}{\partial n_E}\right] = \begin{cases}
    \frac{\partial v_{T_1}}{\partial n_E}-\frac{\partial v_{T_2}}{\partial n_E}  \quad &E \in \Ehint\\
    -\frac{\partial v_{T}}{\partial n_E} \quad &E \in \Ehb
    \end{cases}\quad \text{and} \quad\left\{\frac{\partial v}{\partial n_E}\right\} = \begin{cases}\frac{1}{2} \left( \frac{\partial v_{T_1}}{\partial n_E}+\frac{\partial v_{T_2}}{\partial n_E} \right) \quad &E \in \Ehint\\
    \frac{\partial v_{T}}{\partial n_E} \quad & E \in \Ehb 
    \end{cases}.\] 
Furthermore we define the mean of the second order normal derivative of $w$ on $E$ as
    \[\left\{\frac{\partial^2 w}{\partial n_E^2}\right\} =  \begin{cases}
    \frac{1}{2} \left( \frac{\partial^2 w_{T_1}}{\partial n_E^2}+\frac{\partial^2 w_{T_2}}{\partial n_E^2}  \right) \qquad &E\in \Ehint,\\
    \frac{\partial^2 w_{T}}{\partial n_E^2} \qquad & E\in \Ehb.
    \end{cases}\]
Note that the definition of the second order normal derivative mean is independent of the orientation of $n_E$.\\
The approximation errors will be measured in the mesh-dependent  $H^2$-seminorm $| \cdot|_{2,h}$, which is defined by
\[| v |^2_{2,h} \coloneqq \sumTh |v|^2_{H^2(T)}.\]
When estimating the error, for simplicity, we write $x \lesssim y$, if $x \leq C y$ for a positive constant $C$ independent of mesh size $h$, but it may depend on the polynomial degree $p$ or the penalty parameter $\sigma$.
\section{Two-energies principle}\label{section:3}
The a posteriori error estimator by Braess, Pechstein and Schöberl \cite{BraessPechsteinSchoberl2020} is based on the two-energies principle for the biharmonic problem.
\begin{prop}[Two-energies principle \cite{BraessPechsteinSchoberl2020}]
\label{twoenprinciple}
Let $f_h \in \Hmintwo$ and $\hat{u} \in \HtwoO$ be the solution of the biharmonic equation 
\begin{equation*}
( D^2 \hat{u}, \; D^2 w)_{0,\dom} = \langle f_h, w \rangle \qquad \text{for all } w \in \HtwoO.
\end{equation*}
If  $v \in \HtwoO$ and the tensor $ \sigmaheq \in \Ltwosymtensor$ is equilibrated in the sense that 
\begin{equation}
\label{twoenequpb}
    \langle \divdiv\; \sigmaheq, w \rangle = \langle f_h , w\rangle \qquad \text{for all } w \in \HtwoO,
\end{equation}
then 
\begin{equation}
\label{two_energy}
    \| D^2 \hat{u} - D^2 v \| ^2_{0,\dom} + \|D^2 \hat{u} - \sigmaheq \|^2_{0,\dom} = \| D^2 v - \sigmaheq \|^2_{0,\dom}.
\end{equation}
\end{prop}
Here the $\divdiv$-operator for a symmetric tensor $\tau \in \Ltwosymtensor$ is understood in distributional sense, i.e.\
\begin{equation}
\label{divdiv}
    \langle \divdiv \; \tau , w \rangle \coloneqq (\tau, D^2 w)_{0,\dom} \, \qquad \text{for all } \tau \in \Ltwosymtensor,\; w \in \HtwoO.
\end{equation}
The principle is based on the fact that the primal minimization and the dual maximization formulation of the biharmonic problem yield the same solution, i.e.\ 
\begin{equation*}
 \min_{v\in \HtwoO} \; J_P (v) =  \max_{\tau \in \Ltwosymtensor} \{J_D(\tau)\; | \; \divdiv\; \tau = f_h \; \text{in}\; \Hmintwo\}.
 \end{equation*}
 Here the constraint $\divdiv\; \tau= f_h$ in $\Hmintwo$ is understood in distributional sense and $J_P$ and $J_D$ denote the primal and dual energies, which are defined by
 \begin{equation*}
     \begin{array}{ccc}
         \begin{array}{l}
        \quad \;\, J_P \colon \HtwoO \rightarrow \R \\
         J_P (v) \coloneqq \frac{1}{2} (D^2v\;,D^2v)_{0,\dom} - \langle f_h,v\rangle
         \end{array}
    & \text{and}&
         \begin{array}{l}
         \quad \;\,J_D \colon \; \Ltwosymtensor \rightarrow \R \\
         J_D(\tau) \coloneqq -\frac{1}{2} (\tau, \; \tau)_{0,\dom}
        \end{array}.
    \end{array}
 \end{equation*}
Moreover the orthogonality relation \eqref{two_energy} can be expressed in terms of the primal and dual energies (for more details see \cite{BraessHoppeLinsenmann2018}),
\begin{equation*}
 \| D^2 \hat{u} - D^2 v \| ^2_{0,\dom} + \|D^2 \hat{u} - \sigmaheq \|^2_{0,\dom} = 2\;( J_P(v)-J_D(\sigmaheq)),
 \end{equation*}
 hence the name two-energies principle.\\ \\
Consider the following biharmonic sourceproblem with right-hand side $f \in W$, with $W \coloneqq \Ltwo$ for plate vibration and $W \coloneqq \HoneO$ in case of plate buckling. Find $u\in \HtwoO$ such that
\begin{equation*}
    a(u,v) = b(f,v) \qquad \forall v \in \HtwoO.
\end{equation*}
In order to apply the two-energies principle in a nonconforming setting, we need to consider two additional functions.
Let $\hat{u} \in \HtwoO$ be a solution of the problem with right hand side $f_h = \divdiv \sigmaheq \in \Hmintwo$, with $\sigmaheq$ given and $\uconf \in \HtwoO$ a conforming approximation of the discrete solution $\uh\in \HoneO$ defined below.\\
Then an error bound is obtained by splitting the error via the triangle inequality and estimating the part $\| D^2 \hat{u} - D^2 \uconf \|_{0,\dom}$ by the right-hand side of the two-energies estimate \eqref{two_energy}, i.e.\
\begin{align}
 |u-\uh|_{2,h} &\leq |u-\hat{u}|_{H^2(\dom)} + |\hat{u}-\uconf|_{H^2(\dom)} + |\uconf-\uh|_{2,h}\nonumber\\
 &= \|D^2 u- D^2\hat{u}\|_{0,\dom} +  \| D^2 \hat{u} - D^2 \uconf \|_{0,\dom} + |\uconf-\uh|_{2,h}\nonumber\\
 \label{H2errorest}
 &\leq \underbrace{\|f - \divdiv\;\sigmaheq\|_{-2}}_{\coloneqq\estosc} + \underbrace{\| D^2 \uconf - \sigmaheq \|_{0,\dom}}_{\coloneqq\esteq}+\underbrace{|\uconf-\uh|_{2,h}}_{\coloneqq\estnonconf}.
\end{align}
%
This error bound describes the equilibrated error estimator. A more explicit definition of the estimator, based on the numerical approximation $u_h$, can be found in Section~\ref{section:6}, and an explicit construction of such an equilibrated $\sigmaheq$ and a conforming approximation $\uconf$ is subject of Section~\ref{section:5}.
\section{$C^0$ interior penalty method} \label{section:4}
We consider the $C^0$-conforming, $H^2$-nonconforming finite element space
\begin{equation*}
V_h^{0,p} \coloneqq   V_h^p \cap H^1_0(\dom), 
\end{equation*}
where
\begin{equation*}
V_h^p \coloneqq  \{ v_h\in C^0(\bar{\dom}) \; \vert \;v_h\vert_{T} \in P^p(T),\; T\in \Th\}.
\end{equation*}
Then the $C^0$ interior penalty method reads:\\
Find $( \uh,\lambda_h) \in V_h^{0,p} \times \R_+$ with $\uh \not\equiv 0$ such that
\begin{equation}
\label{c0pb}
    a_h(\uh,v_h) = \lambda_h b(\uh, v_h) \qquad \text{for all } v_h \in V_h^{0,p}.
\end{equation}
Here $b(\cdot,\cdot)$ is defined as in \eqref{b} and the discrete bilinear form $a_h(\cdot,\cdot)$ is defined as follows
\begin{align*}
a_h(\uh,v_h) \coloneqq & \sumTh  \int_{T} D^2 \uh : D^2 v_h \; \dx \\
&\qquad + \sumEh \int_E \Big\{\frac{\partial^2 \uh}{\partial n_E^2}\Big\}\Big[\frac{\partial v_h}{\partial n_E}\Big]+ \Big\{\frac{\partial^2 v_h}{\partial n_E^2}\Big\}\Big[\frac{\partial \uh}{\partial n_E}\Big] \ds\\
    &\qquad +  \sumEh \int_E \frac{\sigma}{h_E}\Big[ \frac{\partial \uh}{\partial n_E}\Big]\Big[\frac{\partial v_h}{\partial n_E}\Big]\;\ds,
\end{align*}
where $\sigma \geq 1$ is a (sufficiently large) penalty parameter.
We estimate the error in a weaker and a stronger mesh-dependent energy norm, $\|\cdot\|_h$ and $\vertiii{\,\cdot\,}_h$, i.e.\
\begin{alignat}{3}
    &\|v\|^2_h  &&\coloneqq \sumTh |v|^2_{H^2(T)} + \sumEh \frac{\sigma}{h_E} \| \; \Big[\frac{\partial v}{\partial n_E} \Big]\|_{0,E}^2 \quad &&\text{for all } v\in V_h^{0,p} + \HtwoO,\nonumber\\
    &\vertiii{v}^2_h &&\coloneqq \|v\|^2_h + \sumEh \frac{h_E}{\sigma}  \|\Big\{\frac{\partial^2 v}{\partial n_E^2}\Big\}\|^2_{0,E}  \quad &&\text{for all } v\in H^s(\dom,\Th), \, s > \frac{5}{2}.\nonumber
\end{alignat}
Note that there holds
\begin{alignat}{3}
    &\|v\|_h &&= |v|_{H^2(\dom)}\qquad\qquad \qquad &&\text{for all } v\in \HtwoO,\nonumber\\
    \label{strongweakhnorm}
&\vertiii{v}_h &&\approx \|v\|_h \qquad\qquad\qquad \qquad \quad &&\text{for all } v \in V_h^{0,p}.\qquad \;\;
\end{alignat}
For the bilinear form $a_h(\cdot,\cdot)$ of the $C^0$ interior penalty method continuity and coercivity with respect to the norm $\|\cdot\|_h$ on $V_h^{0,p}$ was proven in \cite{Brenner2012}. In addition, continuity with respect to $\vertiii{\,\cdot\,}_h$ was shown for solutions $u \in H^{2+\alpha}(\dom)$, with $\alpha > 1/2$. There exist $C_1, C_2 > 0$ provided $\sigma$ is sufficiently large, such that
\begin{alignat}{7}
    \label{contweakh}
    &|a_h(u,v)| &&\leq C_1 \|u\|_h\|v\|_h && \qquad &&\qquad &&\forall u,v &&\in V_h^{0,p} \quad &&\text{(continuity)},\\
    \label{coerciveweakh}
    &a_h(v,v) &&\geq C_2 \|v\|^2_h  &&\qquad &&\qquad &&\quad\forall v&&\in V_h^{0,p} \quad &&\text{(coercivity)},\\
    \label{strongcontinuity}
    &|a_h(w,v)| &&\leq 2 \vertiii{w}_h\vertiii{v}_h&&\qquad &&\forall v,w \in H^{2+ \alpha}(\dom, \Th), &&\qquad \alpha &&> 1/2\, &&\text{(continuity)}.  
\end{alignat}
Due to the choice of clamped boundary conditions solutions are always in $H^{2 + \alpha}(\dom)$, with $\alpha \in (1/2, 1]$.\\
Properties \eqref{strongweakhnorm}, \eqref{contweakh} and \eqref{coerciveweakh} imply that the $C^0$ interior penalty method is well-posed on the space $V_h^{0,p}$ for both norms, provided the penalty parameter $\sigma$ is sufficiently large. Therefore Lax-Milgram's theorem yields existence and uniqueness of solutions for the source problem. Consequently from here on we always assume $\sigma$ to be sufficiently large.\\
For the biharmonic eigenvalue problem it was proven in \cite{BrennerMonkSun2015} that the $C^0$ interior penalty method converges with optimal rates.
\begin{prop}
\label{ThmEvc0convergence}
Let $u\in H^{s+2}(\dom)$, $s \geq \alpha$, be a unit eigenfunction, $\|u\|_b =1$, associated with the eigenvalue $\lambda$ of multiplicity $m$ and let $w^{(1)}_h, \dots, w^{(m)}_h$ denote linearly independent eigenfunctions associated with the $m$ discrete eigenvalues converging to $\lambda$. Let $\lambda_{i,h} ,i = 1,\dots, m$ be the $m$ discrete eigenvalues converging to $\lambda$. Then there exists $u_h \in \text{span}\{w^{(1)}_h, \dots, w^{(m)}_h\}$, $ \|u_h\|_b = 1,$ such that
\begin{align*}
    \|u-u_h\|_h &\leq C h^{\beta},\\
    \|u-u_h\|_b &\leq C h^{\alpha + \beta},\\  
    |\lambda -\lambda_{i,h}| &\leq C h^{2\beta} \qquad \text{for all } i = 1,\dots, m,
\end{align*}
where $\alpha\in (1/2,1]$ is the index of elliptic regularity of $\dom$ and $\beta = \min\{s, p-1\}$.
\end{prop}
\section{Construction of $\sigmaheq$ and $\uconf$} \label{section:5}
We compute the equilibrated tensor $\sigmaheq$ from the solution of the $C^0$ interior penalty method $\uh$. It is chosen from the discrete Hellan-Herrmann-Johnson space
\begin{align*}
  M_h^{p-1} = \{ \tau_h \in \Ltwosymtensor \;\vert & \;\;\tau_h\vert_{T} \in [P^{p-1}(T)]^{2\times 2}_{\text{sym}},\; T\in \Th,\nonumber\\
    \label{defiMh}
&\; n^T \tau_h n \;\text{is continuous at interelement boundaries}\}.
\end{align*}
The approximation $\uconf \in P^{p+5}(\Th) \cap \HtwoO$ of $\uh$ is taken in the family of TUBA \cite{ArgyrisFriedScharpf1968} or the Hsieh-Clough-Tocher \cite{Ciarlet1978} finite element spaces. 
\subsection{Local construction of $\sigmaheq$} \label{section:5.1}
It is known from the literature (see \cite{Comodi1989}) that each tensor $\tau_h \in M_h^{p-1}$ in the discrete Hellan-Herrmann-Johnson space is uniquely defined by its degrees of freedom 
\begin{align*}
    \int_E n_E^T\,\tau_h\,n_E \; q_E \;\ds,\qquad & q_E \in P^{p-1}(E),\; E \in \Eh,\\
    \int_T \tau_h : q_T \; \dx, \qquad & q_T \in [P^{p-2}(T)]^{2\times 2}_{sym}, \; T\in \Th.
    \end{align*}
As in \cite{BraessPechsteinSchoberl2020} the construction of $\sigmaheq \in M_h^{p-1}$ is motivated by the discrete equilibration property,
\begin{equation}
\label{discreteequilibration}
    \langle \divdiv \; \sigmaheq, v_h \rangle = b(f , v_h) \qquad \text{for all } v_h \in V_h^{0,p}.
\end{equation}
Since it is known that the solution $u_h$ of the $C^0$ interior penalty method satisfies
\begin{equation*}
    a_h(u_h,v_h) = b(f,v_h) \qquad \qquad \quad\text{for all } v_h \in V_h^{0,p},
\end{equation*}
we define $\sigmaheq$ such that 
\begin{equation}
\label{equsigma}
\langle \divdiv \; \sigmaheq, v_h \rangle =  a_h(u_h,v_h) \qquad \text{for all } v_h \in V_h^{0,p}
\end{equation}
holds. Thus the equilibration property \eqref{discreteequilibration} is fulfilled.\\ \\
Up to this point we only defined the $\divdiv$-operator by \eqref{divdiv} for functions $v \in \HtwoO$. To define the $\divdiv$-operator for functions in $V_h^{0,p}$, we extend \eqref{divdiv} by the following Green formula, which holds for $w\in H^2(\Omega)$ and $\tau\in [H^2(\Omega)]^{2\times 2}_{sym}$,
\begin{align}
   (\tau,D^2w)_{0,\Omega} &= -\int_{\Omega} \divv (\tau)\cdot \nabla w \; \dx + \int_{\partial \Omega} (\tau n)\cdot \nabla w\;\ds\nonumber\\
   \label{HHJGreen}
    &=  -\int_{\Omega} \divv (\tau)\cdot \nabla w \; \dx + \int_{\partial \Omega} (n^T \tau\; n) \frac{\partial w}{\partial n}\;\ds \\
    &\qquad + \int_{\partial \Omega} (t^T \tau \;n)\frac{\partial w}{\partial t}\;\ds\nonumber.
\end{align}\noindent
Then, for $\tau_h\in M_h^{p-1}$ and $v_h\in V_h^{0,p}$, due to the continuity of $n^T\tau_h n$ and $\partial_t v_h$ at interelement boundaries and the Green's formula \eqref{HHJGreen}, we have
\begin{align*}
\sumTh (\tau_h, D^2 v_h)_{0,T} &=-\sumTh \int_T \divv \tau_h \cdot \nabla v_h\; \dx -\sumEh \int_E n_E^T\tau_h n_E \Big[\frac{\partial v_h}{\partial n_E}\Big]\,\ds\\ 
    &\qquad- \sumEhint\int_E[t_E^T \tau_h \,n_E] \frac{\partial v_h}{\partial t_E}\; \ds.
\end{align*}
\noindent
Here, the last sum can be restricted to interior edges, since the tangential derivative of $v_h$ vanishes along the boundary.\\
On the other hand for $\hat{v}\in \HtwoO$ the jump of the normal derivative of $\hat{v}$ vanishes, i.e.\

    \begin{equation}
     \label{divdivgreen3}
    \langle \divdiv\; \tau_h , \; \hat{v}\rangle = -\sumTh\int_T \divv \tau_h \cdot \nabla  \hat{v}\; \dx  - \sumEhint\int_E[t_E^T \tau_h n_E] \frac{\partial \hat{v}}{\partial t_E}\; \ds.
    \end{equation}
\noindent
To extend equality \eqref{divdivgreen3} to discrete test functions $v_h\in V_h^{0,p}$, we define
\begin{equation}
\label{divdivextended}
     \langle \divdiv\; \tau_h , \; v_h\rangle \coloneqq \sumTh \int_T \tau_h: D^2 v_h\; \dx +\sumEh \int_E n_E^T \tau_h n_E \Big[\frac{\partial v_h}{\partial n_E}\Big]\;\ds.
\end{equation}
\noindent
Since the second term vanishes for $v_h\in \HtwoO$, the definition \eqref{divdivextended} is a consistent (continuous) extension of the $\divdiv$-operator to $v\in \HtwoO + V_h^{0,p}$.\\ \\
Using the extended definition of the $\divdiv$-operator, we are able to construct the equilibrated moment tensor $\sigmaheq$, by defining its moments via\\
\begin{align}
\int_E \big(n_E^T \sigmaheq n_E \big)\; q_E\;\ds & =\int_E \Big(\{ n_E^T D^2u_h n_E\}+\frac{\sigma}{h_E}\Big[\frac{\partial u_h}{\partial n_E}\Big]\Big)\; q_E \;\ds\nonumber\\
\label{edgesigmamom}
&\qquad \qquad\qquad \text{for all } q_E\in P^{p-1} (E), \; E \in \Eh,\\
\int_T \sigmaheq :\; q_T \; \dx &= \int_T D^2u_h:\; q_T\; \dx + \sum_{E\subset \partial T}\int_E\gamma_E \Big[\frac{\partial u_h}{\partial n_E}\Big]\big( n_E^T q_T \,n_E\big)\;\ds\nonumber\\
\label{volsigmamom}
&\qquad \qquad \qquad \text{for all } q_T \in [P^{p-2}(T)]^{2\times2}_{\text{sym}}, \; T\in  \Th,
\end{align}
where 
\begin{equation}
\gamma_E = \begin{cases}\frac{1}{2} &\qquad E\in \Ehint,\\ 1 &\qquad E \in \Ehb.
\end{cases}
\end{equation}
Choosing piecewise $q_T = D^2v_h \in [P^{p-2}(T)]^{2\times2}_{\text{sym}}$ for each triangle $T\in \Th$ and $q_E = [\partial v_h/ \partial n_E ]$ for each edge $E\in \Eh$ this definition yields the discrete equilibration property, i.e.\ for all $v_h \in V_h^{0,p}$ we have  
\begin{align}
\langle \divdiv \; \sigmaheq , \; v_h\rangle =& \sumTh \int_T \sigmaheq : D^2v_h \; \dx + \sumEh \int_E n_E^T \sigmaheq n_E \Big[\frac{\partial v_h}{\partial n_E}\Big]\ds \nonumber\\
=& \sumTh \Bigg(\int_T D^2u_h:\;  D^2v_h\; \dx + \sum_{E\subset \partial T}\int_E\gamma_E \Big[\frac{\partial u_h}{\partial n_E}\Big]\big( n_E^T D^2v_h\,n_E\big)\;\ds \Bigg)\nonumber\\
\label{disceqpropsigma}
 &+ \sumEh \int_E \Big(\{ n_E^T D^2u_h n_E\}+\frac{\sigma}{h_E}\Big[\frac{\partial \uh}{\partial n_E}\Big]\Big)\; \Big[\frac{\partial v_h}{\partial n_E}\Big] \;\ds \\
=&\ a_h(\uh,v_h).\nonumber
\end{align}
\noindent
The definition of $\gamma_E$ ensures that the second sum in the second line of \eqref{disceqpropsigma} turns into the integrand $[\partial u_h/\partial n_E]\; \{n_E^T D^2v_h\,n_E\} $ after reordering the boundary integrals with respect to edges $E\in \Eh$.
\subsection{Global construction of $\sigmaheq$}\label{section:5.2}
Alternatively the equilibrated moment tensor $\sigmaheq\in M_h^{p-1}$ can be computed globally using the \emph{Hellan-Herrmann-Johnson method}.\\
Find $(\hat{u}_h, \sigmaheq) \in V_h^{0,p} \times M_h^{p-1}$ such that
\begin{align*}
     (\sigmaheq, \tau_h)_{0,\dom} - \langle \divdiv \; \tau_h , \; \hat{u}_h\rangle &= 0 \qquad &\text{for all } \tau_h \in M_h^{p-1},\\   
    - \langle \divdiv \; \sigmaheq , \; v_h\rangle & = - b(\lambda_h u_h, v_h) \qquad &\text{for all } v_h\in V_h^{0,p},
\end{align*}
for the approximate eigenpair $(\lambda_h,u_h) \in \R_+\times V_h^{0,p}$. Note that this involves solving a global system, which is more costly compared to the local construction which can be parallelized.
\subsection{Construction of $\uconf$}\label{section:5.3}
The conforming approximation $\uconf \in P^{p+5}(\Th) \cap\HtwoO$ from the TUBA finite element space, can be found by computing the $L^2$-projection of the Hessian matrix of $\uh$, i.e.\ we globally solve
\begin{equation}
    \label{h2proj}
    \int_{\dom} D^2\uconf:D^2 v_h\, \dx = \int_{\dom} D^2_h\uh:D^2 v_h\, \dx \qquad \text{for all } v_h \in P^{p+5}(\Th) \cap \HtwoO, \nonumber
\end{equation}
which is computationally expensive.
To compute $\uconf$ locally, we choose a $C^1$-partition of unity. For a vertex $z \in \Vh$, let $\varphi_z \in C^1(\dom)\cap H^2(\omega_z)$, be the $P^5(\Th)$ Argyris basis function corresponding to the vertex value at $z$ with support on the vertex patch $\wz$. For an inner vertex $z \in \Vhint$, we choose $\varphi_z$ such that 
\begin{equation*} 
\varphi_z|_{\partial \wz} \equiv 0 \quad \text{and}\quad \nabla \varphi_z |_{\partial \wz}\equiv 0.
\end{equation*}
In case $z \in \Vhb$ is a boundary vertex we set 
\begin{equation*} 
\varphi_z|_{(\partial \wz\backslash\mathcal{E}^b_z)} \equiv 0 \quad \text{and}\quad \nabla \varphi_z |_{(\partial \wz\backslash\mathcal{E}^b_z)}\equiv 0.
\end{equation*}
Here $\mathcal{E}^b_z$ denotes the set of boundary edges of $\dom$, which have the vertex $z$ as an endpoint.
This partition of unity leads to the local patchwise $L^2$-projection of the Hessian matrix of $\uh$, i.e.\ we locally solve
\begin{equation*}
    \int_{\wz} D^2 w^{\operatorname{conf}}_z : D^2 v_h \, \dx = \int_{\wz} D^2_h (\varphi_z \uh): D^2 v_h\, \dx \quad \text{for all } v_h \in P^{p+5}(\Th) \cap \HtwoOwz,
\end{equation*}
and then set
\begin{equation*}
    \uconf = \sum_{z \in \Vh} w^{\operatorname{conf}}_z.
\end{equation*} 
\section{Equilibrated a posteriori error estimator}\label{section:6}
Let $u$ and $u_h$ be the solutions of the discrete and continuous biharmonic source problems with general right hand-side  $f\in W$.
The equilibrated a posteriori error estimator is defined as
\begin{equation}
\eta^2(f,u_h,\dom) \coloneqq \left(\left(\sumTh \left(\estnonconf_T\right)^2\right)^{1/2} + \left( \sumTh \left(\esteq_T\right)^2\right)^{1/2} \right)^2 + \sumEh \left(\estjump_E\right)^2.
\end{equation}
Here the estimator parts are defined by
\begin{alignat}{3}
    &\esteq_T &&\coloneqq  \| D^2 \uconf - \sigmaheq \|_{0,T},\qquad &&T \in \Th, \nonumber\\
    &\estnonconf_T &&\coloneqq \|D^2\uconf-D_h^2 u_h\|_{0,T},\qquad &&T \in \Th, \nonumber\\
    &\estjump_E &&\coloneqq \sigma^{1/2}h_E^{-1/2} \| \Big[\frac{\partial u_h}{\partial n_E}\Big]\|_{0,E}, \qquad &&E \in \Eh.
\end{alignat}   
From the definition of the mesh dependent energy norm $\|\cdot\|_h$ and the error bound \eqref{H2errorest} it follows that for a constant $C > 0$ the error estimate,
\begin{equation}
\label{relsource}
    \|u-u_h\|_h \leq 
  \eta(f,u_h,\dom) + \, C\, \operatorname{osc}_h(f) \nonumber
\end{equation}
holds. Here the data oscillation is denoted by
\begin{equation*}
    \operatorname{osc}_h^2(f)\coloneqq   \sumTh \operatorname{osc}^2_T(f) \quad \text{with} \quad \operatorname{osc}^2_T(f) \coloneqq \begin{cases} h^4_T \| f-\varPi_{p-3} f\|^2_{0,T} & \quad \text{for \emph{plate vibration},}\\
    h^2_T \| \nabla f- \nabla\varPi_{p-1} f\|^2_{0,T} &\quad \text{for \emph{plate buckling}.}
    \end{cases}
\end{equation*}
For plate vibration the data oscillation term is known to be of higher order, see \cite{BraessPechsteinSchoberl2020}. More precisely for  $f \in \Ltwo$ and for $\varPi_{p-3} f \in P^{p-3}(\Th)$ the elementwise $L^2$-projection of $f$ onto $P^{p-3}(\Th)$ (for $p=2$ we take $ \varPi_{-1} f \equiv 0$), there exists a $c>0$ such that
\begin{equation}
\label{dataoscestimate}
   \estosc = \|\divdiv\;\sigmaheq - f\|_{-2} \leq c \,\operatorname{osc}_h(f).
\end{equation}
The corresponding data oscillation estimate for plate buckling can be obtained analogous to the proof of Lemma 6.1 in \cite{BraessPechsteinSchoberl2020}. Here the constant $c > 0$ stems from the interpolation estimate
\begin{equation*}
 \| \nabla(v - I_h(v))\|_{0,T} \leq c h_T \|D^2 v\|_{0,T}
\end{equation*}
for the interpolation operator $I_h : \HtwoO \rightarrow V_h^{0,p}$ by Comodi (cf. \cite{Comodi1989}, Proposition 3.2).
Therefore $\estosc$ can be omitted in the numerical experiments on fine meshes. Furthermore, it was proven in \cite{BraessPechsteinSchoberl2020} that the equilibrated estimator part $\esteq_T$ is locally efficient for the biharmonic source problem for plate vibration, since it can be bounded in terms of the residual-based estimator. More precisely, the equilibrated estimator part is bounded by 
\begin{equation*}
    \left(\esteq_T\right)^2 \leq 2 \left(\estnonconf_T\right)^2 + 2 \|\sigmaheq- D^2 u_h\|^2_{0,T}
\end{equation*}
and for the second term
\begin{equation}
\label{eq:etaeqeff}
    \|\sigmaheq- D^2 u_h\|^2_{0,T} \lesssim \sum_{E \in \partial T} h_E^{-1} (1+\sigma)^2  \|\left[ \frac{\partial u_h}{\partial n_E}\right]\|_{0,E}^2 +  \sum_{E \in \partial T \cap \Ehint} h_E\| \left[\frac{\partial^2 u_h}{\partial n_E^2}\right]\|_{0,E} 
\end{equation}
holds, where the constant depends on the shape regularity of $\Th$ and the polynomial degree $p$. Due to the proof of Theorem 4.1 in \cite{BrennerGudiSung2010}, these residual error estimator parts are locally efficient. In case of plate buckling these residual error estimator parts can also be proven to be locally efficient using local bubble functions and the error equation
\begin{align*}
    \int_{\dom} D^2(u-u_h):D^2v\dx &= \sumTh \int_T (-\Delta f - \Delta^2u_h)\,v\,\dx + \sumEh \int_E \left[\frac{\partial f}{\partial n_E}\right] v\,\ds\\
    &\quad+ \sumEh \int_E \left( \left[\frac{\partial (\Delta_h u_h)}{\partial n_E}\right]v - \left[(D^2_hu_h) n_E\right] \cdot \nabla v \right)\ds
\end{align*}
for $ f = \lambda_h u_h\in H^1_0(\Omega)$ and $v \in \HtwoO$, similar to the proof of Theorem 4.7 in \cite{DongMascottoSutton2021}.
The conforming approximation $\uconf \in V_h^{\operatorname{conf}}$ is constructed by a postprocessing from the finite element approximation $\uh\in V_h^{0,p}$. In the case that $V_h^{\operatorname{conf}}$ is chosen as the classical Hsieh-Clough-Tocher $C^1$ conforming finite element space it is known that the conforming estimator part is bounded by the jump estimator part
\begin{equation*}
    \sumTh \left( \estnonconf_T \right)^2 \leq C \, \sumEh \left( \estjump_E \right)^2
\end{equation*}
up to an unknown constant $C >0$, see \cite{BrennerGudiSung2010}.
\section{A posteriori estimates for the eigenvalue problem}\label{section:7}
To prove reliability and efficiency of the equilibrated error estimator for the biharmonic eigenvalue problem we consider the weak solution $z \in H^{s + 2}(\dom)\cap H^2_0(\dom)$, $s \geq \alpha$ to the biharmonic boundary value problem
\begin{equation}
      \label{probz}
         a(z,v) = \lambda_h b(u_h,v) \quad \text{for all } v\in \HtwoO.
\end{equation}
Here $(\lambda_h,u_h)\in\R_+ \times V_h^{0,p}$ is the discrete eigenpair computed with the $C^0$ interior penalty method and $\alpha \in (1/2,1]$ is the index of elliptic regularity of $\dom$.
\begin{thm}[Reliability and efficiency]
Let $(\lambda_h,u_h)\in\R_+ \times V_h^{0,p} ,u_h \not\equiv 0$ be the jth eigenpair of \eqref{c0pb}, $\|u_h\|_b = 1$ and $\lambda \in \R_+$ the jth eigenvalue of \eqref{weak_form}. Then there exists an eigenfunction $u \in H^{s + 2}(\dom)\cap H^2_0(\dom)$, $s \geq \alpha$ corresponding to $\lambda$ with $\|u\|_b = 1$ such that for $h$ properly small there exist constants $C >0$ such that
\begin{equation}
\label{EWReliability}
   \|u -u_h\|_h \leq\eta(\lambda_h u_h,u_h,\dom) + c\operatorname{osc}_h(\lambda_h u_h) +C(h.o.t.)
\end{equation}
and
\begin{equation}
   \label{EWEfficiency}
   \eta^2(\lambda_h u_h,u_h,\dom) \lesssim \sigma\|u-u_h\|_h^2 
   + \operatorname{osc}^2_h(\lambda_h u_h) 
   + \sigma\left(h.o.t.\right)^2
\end{equation}
holds. Here 
\begin{equation*}
    h.o.t. \coloneqq |\lambda-\lambda_h| +\lambda \|u-u_h\|_b \simeq  \mathcal{O}(h^{\alpha + \beta})
\end{equation*}
with $\beta = \min \{s, p-1\}$ and $\alpha \in (1/2, 1]$ the elliptic regularity of $\dom$.
By $\operatorname{osc}_h(\lambda_h u_h)$ we denote the oscillation of $\lambda_h u_h$, (cf. \eqref{eq:etaeqeff})
\begin{equation*}
   \operatorname{osc}_h^2(\lambda_h u_h)\coloneqq   \sumTh \operatorname{osc}^2_T(\lambda_h u_h),
\end{equation*}
with
\begin{equation*}
  \operatorname{osc}^2_T(\lambda_h u_h) \coloneqq \begin{cases} h^4_T \| \lambda_h u_h-\varPi_{p-3}(\lambda_h u_h)\|^2_{0,T} & \quad \text{for \emph{plate vibration},}\\
    h^2_T \| \nabla \lambda_h u_h- \nabla\varPi_{p-1} (\lambda_h u_h)\|^2_{0,T} &\quad \text{for \emph{plate buckling}.}
    \end{cases}
\end{equation*}
The $L^2$-orthogonal projection of $\lambda_h u_h$ onto $P^{q}(\Th)$ is denoted by $\varPi_{q}(\lambda_h u_h) \in P^{q}(\Th)$. 
\end{thm}
\begin{proof}
(i) Let $z \in H^{s + 2}(\dom)\cap H^2_0(\dom)$ be a solution of \eqref{probz}.
To prove reliability we first insert $z$ and use the triangle inequality to estimate
\begin{equation}
\label{triangleZ}
    \|u-u_h\|_h \leq \|z-u_h\|_h + |u-z|_{\Htwo}.
\end{equation}
Since $u-z \in H^{s + 2}(\dom)\cap H^2_0(\dom) \subset \HtwoO$, the mesh-dependent norm $\|\cdot\|_h$ and the $H^2$-seminorm coincide. It is known that the estimator reliably bounds the error $\|z-u_h\|_h$ of the biharmonic boundary value problem \eqref{probz} (see \cite{BraessPechsteinSchoberl2020}), i.e. 
\begin{equation*}
\|z-u_h\|_h \leq \eta(\lambda_h u_h,u_h,\dom) + \, c\, \operatorname{osc}_h(\lambda_h u_h).
\end{equation*}
Therefore it only remains to find an estimate for $|u-z|_{\Htwo}$.\\
Applying the Cauchy-Schwarz inequality and the Poincar\'{e}-Friedrichs inequality, i.e.\\
\begin{equation}
\label{poincare}
    \exists C>0: \quad \|v\|_b \leq C |v|_{\Htwo}\quad \text{for all } v\in \HtwoO,
\end{equation}
we compute
\begin{align}
    |u-z|_{\Htwo}^2 &= a(u-z,u-z)\nonumber\\
    &= b(\lambda u-\lambda_h \uh, u-z) \nonumber \\
    &\overset{C.S.}{\leq} \|\lambda u- \lambda_h \uh\|_b \|u-z\|_b \nonumber \\
    &\overset{\eqref{poincare}}{\leq} C\|\lambda u- \lambda_h \uh\|_b |u-z|_{\Htwo}. \nonumber
\end{align}
This yields the estimate
\begin{align}
    |u-z|_{\Htwo}  &\leq  C\|\lambda u- \lambda_h \uh\|_b \nonumber \\
     &= C \| \lambda u -\lambda u_h +\lambda u_h - \lambda_h u_h\|_b\nonumber\\
      \label{neededforefficienc}
     &\overset{\|u_h\|_b = 1}{\leq} C( \lambda \|u-u_h\|_b +|\lambda -\lambda_h|).
\end{align}
Inserting \eqref{neededforefficienc} into \eqref{triangleZ} concludes the proof of reliability estimate \eqref{EWReliability}.\\
(ii) We prove the efficiency estimate \eqref{EWEfficiency} with a similar strategy.\\
Let $z \in H^{s + 2}(\dom)\cap H^2_0(\dom)$ be a solution of \eqref{probz}.
Due to the efficiency of the estimator for the biharmonic boundary value problem \eqref{eq:etaeqeff} and the estimate \eqref{neededforefficienc}, we have
\begin{align*}
    \left(\esteq\right)^2 &\lesssim\|\sigmaheq- D^2 u_h\|^2_{0,\dom} +\left(\estnonconf\right)^2\\
    &\overset{\eqref{eq:etaeqeff}}{\lesssim} \sigma \|z-u_h\|_h^2 + \operatorname{osc}^2_h(\lambda_h u_h)+ \left(\estnonconf\right)^2\\
    &\lesssim \sigma|z-u|_{\Htwo}^2 + \sigma\|u-u_h\|_h^2 + \operatorname{osc}^2_h(\lambda_h u_h)+\left(\estnonconf\right)^2\\
    &\overset{\eqref{neededforefficienc}}{\lesssim} \sigma \|u-u_h\|_h^2 
    + \left(\estnonconf\right)^2
    + \operatorname{osc}^2_h(\lambda_h u_h)
    + \sigma\left(\lambda \|u-u_h\|_b +|\lambda -\lambda_h|\right)^2.
\end{align*}
Assuming $\uconf$ was chosen from the Hsieh-Clough-Tocher finite element space we bound $\sumTh\left(\estnonconf_T\right)^2 \lesssim \sumEh \left(\estjump_E\right)^2$. Together with $ \sumEh\left(\estjump_E\right)^2 \leq \|u-u_h\|_h^2$ this yields \eqref{EWEfficiency},
which concludes the proof.
\end{proof}
To bound the eigenvalue error we need the following Lemma.
\begin{lem}
\label{Lemforewerror}
Let $(\lambda_h,u_h)\in\R_+ \times V_h^{0,p} ,u_h \neq 0$ be the jth eigenpair of \eqref{c0pb}, $\|u_h\|_b = 1$ and $\lambda \in \R_+$ the jth eigenvalue of \eqref{weak_form}. Then for an eigenfunction $u \in H^{s + 2}(\dom)\cap H^2_0(\dom)$, $s \geq \alpha$, $\alpha \in (1/2, 1]$, corresponding to $\lambda$ with $\|u\|_b = 1$, it holds that
\begin{equation}
\label{lemmafuerefficiency}
    a_h(u-u_h,u-u_h) = \lambda_h -\lambda +\lambda \|u-u_h\|_b^{2}.
\end{equation}
\end{lem}
\begin{proof}
Let $(\lambda, u) \in \R_+ \times H^{s + 2}(\dom)\cap H^2_0(\dom)$ be an eigenpair of \eqref{weak_form} and $(\lambda_h, u_h) \in \R_+ \times V_h^{0,p}$ an eigenpair of the discrete problem \eqref{c0pb}. Due to consistency, i.e.\\
\begin{equation}
\label{cons1}
    a_h(u,v_h) = b(\lambda u, v_h) \qquad \text{for all } v_h \in V_h^{0,p},
\end{equation}
and the equivalence of bilinear forms $a(\cdot,\cdot)$ and $a_h(\cdot,\cdot)$ for functions in $H^{s + 2}(\dom)\cap H^2_0(\dom)$, i.e.\
\begin{equation}
\label{cons2}
    a_h(u,v) = a(u,v) \qquad \text{for all } u,v \in H^{s + 2}(\dom)\cap H^2_0(\dom)
\end{equation}
we deduce
\begin{equation*}
\begin{array}{rcl}
    a_h(u-u_h,u-u_h) &= & a_h(u,u)- 2a_h(u,u_h)+a_h(u_h,u_h)\\
    &\overset{\eqref{cons2},\eqref{cons1}}{=}&  a(u,u) -2 \lambda b(u,u_h) + a_h(u_h,u_h)\\
    &\overset{\eqref{weak_form},\eqref{c0pb}}{=} &\lambda b(u,u) - 2\lambda b(u,u_h) + \lambda_h b(u_h,u_h)\\
    &\overset{\|u\|_b=\|u_h\|_b=1}{=} &\lambda + \lambda_h - 2 \lambda b(u,u_h)\\
    &=& \lambda_h - \lambda + \lambda(b(u,u) - 2 b(u,u_h) + b(u_h,u_h))\\
    &= &\lambda_h - \lambda + \lambda \|u-u_h\|_b^2.
\end{array}
\end{equation*}
$\,$
\end{proof}
Using Lemma \ref{Lemforewerror} we are able to prove the following eigenvalue error estimate.
\begin{thm}[Eigenvalue error estimates]
Let $(\lambda_h,u_h)\in \R_+ \times V_h^{0,p} ,u_h \neq 0$ be the jth eigenpair of \eqref{c0pb}, $\|u_h\|_b = 1$ and $\lambda \in \R_+$ the jth eigenvalue of \eqref{weak_form}. Then there exists an eigenfunction $u \in H^{s + 2}(\dom)\cap H^2_0(\dom)$, $s\geq \alpha$, $\alpha \in (1/2, 1]$ corresponding to $\lambda$ with $\|u\|_b = 1$, such that for $h$ sufficiently small, there holds
\begin{align}
 \label{reliabilityeigenvalbiharm}
    |\lambda-\lambda_h| &\lesssim \eta^2(\lambda_hu_h,u_h,\dom) 
    + \sumTh h_T^{2s} \|u-\Pi_h u \|^2_{H^{s + 2}(T)} 
    + (\lambda + \lambda^2) \|u-u_h\|_b^2,
\end{align}
\end{thm}
\begin{proof}
We estimate the eigenvalue error by the error in the energy norm, using \eqref{lemmafuerefficiency}. Since the $C^0$ interior penalty method is a nonconforming method, we do not know whether $\lambda_h$ is greater or smaller than $\lambda$ a priori. Hence  we estimate
\begin{align*}
    |\lambda-\lambda_h| &\leq |a_h(u_h-u,u_h-u)|+ \lambda \|u-u_h\|_b^2\\
    &\overset{\text{\eqref{strongcontinuity}}}{\lesssim} \vertiii{u_h-u}^2_h + \lambda \|u-u_h\|_b^2.
\end{align*}
In the last inequality we used the continuity \eqref{strongcontinuity} for functions in $ H^{s+2}(\dom, \Th)$ with $s \geq \alpha > 1/2$.
To estimate the eigenvalue error by the eigenfunction error in the mesh-dependent energy norm $\|\cdot\|_h^2$, we introduce the Lagrange nodal interpolation operator $\Pi_h : C(\bar{\dom}) \rightarrow V_h^{0,p}$. For this operator the following standard interpolation error estimates are known from the literature \cite{BrennerSung2005}:
\begin{equation}
\label{interpoldreifachnorm}
    \vertiii{u-\Pi_hu}_h \leq C \left(\sumTh h_T^{2s} \|u\|^2_{H^{s+2}(T)}\right)^{1/2}.
\end{equation}
where $s \geq \alpha \in (1/2, 1]$ is the index of elliptic regularity of $u$.\\
Since $u_h- \Pi_h u \in V_h^{0,p}$ we make use of the equivalence of norms \eqref{strongweakhnorm},
\begin{align}
|\lambda-\lambda_h| &\lesssim \vertiii{u_h -\Pi_h u + \Pi_h u - u}^2_h  + \lambda \|u-u_h\|_b^2\nonumber\\
    &\leq (\vertiii{u_h -\Pi_h u}_h + \vertiii{u -\Pi_h u}_h)^2  + \lambda \|u-u_h\|_b^2\nonumber\\
    &\overset{\text{\eqref{strongweakhnorm}}}{\lesssim} \left(\|u_h -\Pi_h u\|_h + \vertiii{u -\Pi_h u}_h\right)^2  + \lambda \|u-u_h\|_b^2. \nonumber
\end{align}
Since $\|\cdot\|_h \leq \vertiii{\,\cdot\,}_h$ for all $v \in H^{s+2}(\dom)\cap H^2_0(\dom)+V_h^{0,p}$ and $\Pi_h(\Pi_h u) = \Pi_h u$ we have
\begin{align}
    |\lambda-\lambda_h|  &\lesssim ( \|u-u_h\|_h  + \|u-\Pi_h u\|_h + \vertiii{u-\Pi_h u}_h)^2 + \lambda \|u-u_h\|_b^2 \nonumber\\
    &\lesssim \|u-u_h\|_h^2 + \vertiii{u-\Pi_h u}_h^2 + \lambda \|u-u_h\|_b^2\nonumber\\
    &= \|u - u_h\|_h^2 + \vertiii{u-\Pi_hu -\Pi_h(u-\Pi_hu)}_h^2+ \lambda \|u-u_h\|_b^2. \nonumber
\end{align}
Application of the interpolation estimate \eqref{interpoldreifachnorm} and the reliability estimate \eqref{EWReliability} yields the error bound
\begin{align}
 |\lambda-\lambda_h| & \lesssim  \|u-u_h\|_h^2 +  \sumTh h_T^{2s} \|u-\Pi_h u \|^2_{H^{s+2}(T)} + \lambda \|u-u_h\|_b^2\nonumber\\
 &\lesssim \Big( \eta (\lambda_h u_h,u_h,\dom)+ |\lambda-\lambda_h| +\lambda \|u-u_h\|_b \Big)^2 \nonumber\\
 &\qquad +\sumTh h_T^{2s} \|u-\Pi_h u \|^2_{H^{s+2}(T)} + \lambda \|u-u_h\|_b^2\nonumber\\
 &\lesssim \eta^2(\lambda_hu_h,u_h,\dom) +  \sumTh h_T^{2s} \|u-\Pi_h u \|^2_{H^{s+2}(T)}\nonumber \\
    \label{ewestimateestimator}
    &\qquad+ |\lambda-\lambda_h|^2 +  (\lambda + \lambda^2) \|u-u_h\|_b^2. 
\end{align}
For sufficiently small $h$ ($h \ll 1$) we can assume that the eigenvalue error squared on the right-hand side of \eqref{ewestimateestimator} is small enough to be absorbed by the eigenvalue error on the left-hand side, i.e.\ we have
\begin{align}
  |\lambda-\lambda_h|   &\lesssim \eta^2(\lambda_hu_h,u_h,\dom) \nonumber \\
    &\quad  + \sumTh h_T^{2s} \|u-\Pi_h u \|^2_{H^{s+2}(T)}+ (\lambda + \lambda^2) \|u-u_h\|_b^2, 
\end{align}
which concludes the proof of the reliability.
\end{proof}
\begin{bem}
When specifically taking $p = 2$ and $s = \alpha = 1$ for the unit square and assuming $\Th$ is a quasi-uniform mesh, we know that  
\begin{equation*}
\sumTh h_T^{2s} \|u-\Pi_h u \|^2_{H^{s+2}(T)} \lesssim h^2,
\end{equation*}
which is of the same order as the eigenvalue error. Unfortunately, in general the term $ \sumTh h_T^{2s} \|u-\Pi_h u \|^2_{H^{s+2}(T)}$ is of lower order than the eigenvalue error. Still the numerical experiments of Section~\ref{section:8} show that we get reliable error estimates, due to the sufficient mesh-grading by the adaptive algorithm.
\end{bem}
\section{Numerical experiments}\label{section:8}
In this section we report on the behavior of the equilibrated error estimator.
All experiments were conducted in MATLAB R2025b using the finite element toolbox fem4mat \cite{fem4mat} . Moreover the implementation of the Hellan-Herrmann-Johnson space is based on tangential-displacement and normal-normal-stress continuous mixed finite elements (see \cite{PechsteinSchoberl2011}).\\ \\
The biharmonic eigenvalue problems for plate vibration and plate buckling are solved using the equilibrated error estimator in a standard adaptive finite element algorithm. The sparse eigenvalue solver ``eigs" is used to solve the linear system arising from the $C^0$ interior penalty method. According to \cite{JiSunYang2014} the penalty parameter is chosen as $\sigma = 3(p-1)p$ for polynomials of degree $p$. The equilibrated estimator and its components, $\sigmaheq$ and $\uconf$, are computed as described in Section~\ref{section:5} and the standard bulk marking strategy \cite{Dorfler1996} with bulk parameter $\theta = 0.5$ is used to mark elements for refinement. Then the marked elements are either refined via newest vertex bisection or using $p$-refinement.\\ \\
The conforming version $\uconf$ is computed as described in Section~\ref{section:5.3}, using higher order TUBA finite element spaces. To compare the local computational method for $\uh$ (Section~\ref{section:5.1}) to the global computational method (Section~\ref{section:5.2}), we project $\uh$ onto the TUBA finite element space of degree $p+5$, when computing $\uconf$ globally.
\subsection{Vibration on the unit square} \label{section:8.1}
We consider $\Omega$ to be the unit square $[0,1]^2$ and solve the biharmonic eigenvalue problem for plate vibration with the adaptive finite element loop described above. We compute approximations of the first eigenvalue, with reference value $\lambda_1 \approx 1294.93397959$. \\
      \begin{figure}[H]
        \centering
        \begin{subfigure}[b]{0.475\textwidth}
            \centering
        \includegraphics[width=\textwidth]{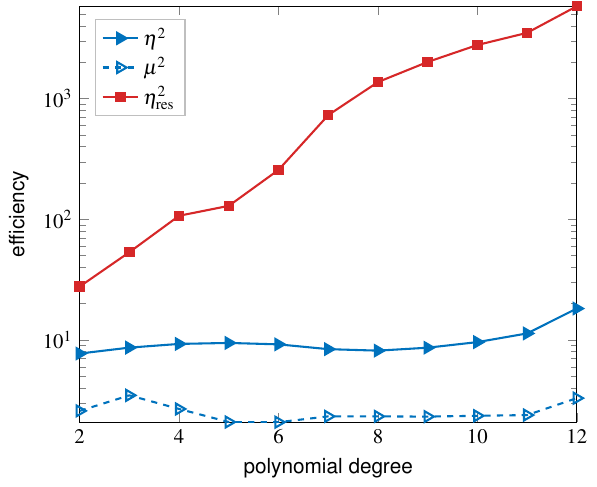}
            \caption[]%
            {{\small }}    
            \label{fig:V_P_res}
        \end{subfigure}
        \hfill
        \begin{subfigure}[b]{0.475\textwidth}  
            \centering 
            \includegraphics[width=\textwidth]{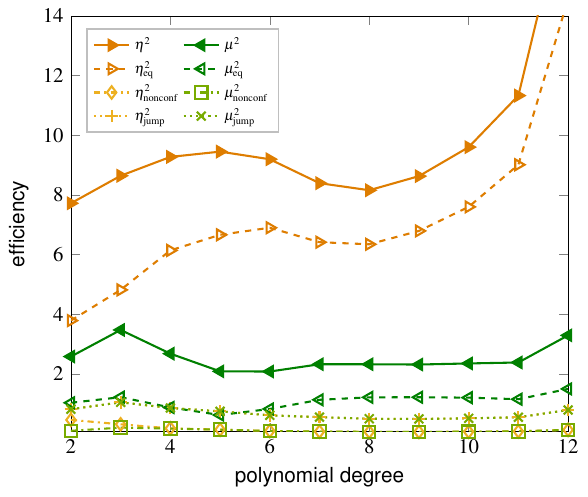}
            \caption[]%
            {{\small }}    
            \label{fig:V_P_parts}
        \end{subfigure}
        \caption[ ]
        {\small Efficiency of (a) estimators and (b) equilibrated estimator parts for plate vibration on square domain using $p$-refinement.}
        \label{fig:VP}
\end{figure}
\noindent First we take a look at the efficiency index of the estimators, i.e.\
\begin{equation}
\text{eff} = \frac{\eta^2}{|\lambda-\lambda_h|}. \nonumber
\end{equation}
The efficiency plots in Figure~\ref{fig:VP} depict numerical results for $p$-refinement on an initial mesh consisting of $8$ triangles. In Figure~\ref{fig:V_P_res} we compare the efficiency of the locally ($\eta^2$) and globally ($\mu^2$) constructed squared equilibrated estimator to the efficiency of the $hp$-variant of the squared residual-based error estimator ($\estres^2$) by Brenner, Gudi and Sung \cite{BrennerGudiSung2010}, 
\begin{equation}
\label{etares}
    \estres \coloneqq \left[ \sumTh \eta_T^2 +\sumEh\eta_{E,1}^2 + \sumEhint ( \eta_{E,2}^2 + \eta_{E,3}^2)\right]^{1/2},
\end{equation}
where
\begin{align*}
T \in \Th:\;\;\, \qquad \eta_T &\coloneqq \begin{cases} \left(\frac{h_T}{p}\right)^2 \|\lambda_h u_h -\Delta^2u_h\|_{0,T}& \quad \text{for \emph{plate vibration},}\\
\left(\frac{h_T}{p}\right)^2 \|-\lambda_h\Delta u_h-\Delta^2u_h\|_{0,T}& \quad \text{for \emph{plate buckling},}
\end{cases}\\
E \in \Eh: \qquad \eta_{E,1} &\coloneqq \sigma h_E^{-1/2} \|[\partial u_h/\partial n_E]\|_{0,E},\\
E \in \Ehint: \qquad \eta_{E,2} &\coloneqq \left(\frac{h_E}{p}\right)^{1/2} \| [(n^T D^2u_h n)]\|_{0,E},\\
\eta_{E,3}&\coloneqq \left(\frac{h_{E}}{p}\right)^{3/2}\| [\partial (\Delta u_h) /\partial n_E]\|_{0,E}.
\end{align*}
Both constructions of the equilibrated estimator are more efficient for $p$-refinement than the residual-based estimator. Figure \ref{fig:V_P_parts} depicts the efficiency contributions of the squared estimator parts for the local ($\eta^2$) and global ($\mu^2$) construction of the equilibrated estimator. In both cases the squared equilibrated part $\left(\esteq\right)^2$ dominates the square nonconforming and jump estimator parts, $\left(\estnonconf\right)^2$  and $\left(\estjump\right)^2$.
\begin{figure}[H]
        \begin{subfigure}[b]{0.475\textwidth}   
            \centering 
            \includegraphics[width=\textwidth]{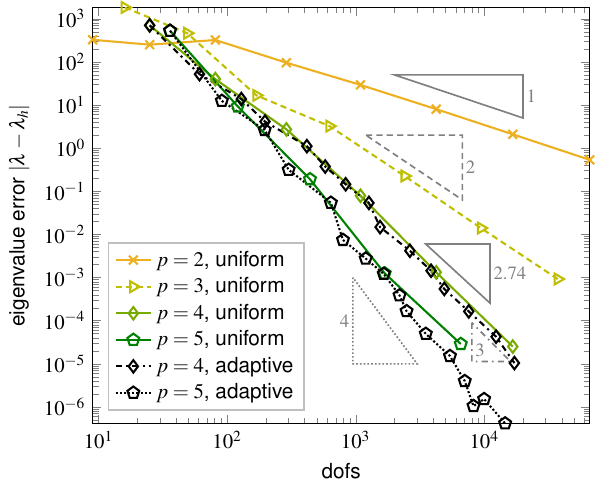}
            \caption[]%
            {{\small}}    
            \label{fig:V_H_error}
        \end{subfigure}
        \hfill
        \begin{subfigure}[b]{0.475\textwidth}   
            \centering 
            \includegraphics[width=\textwidth]{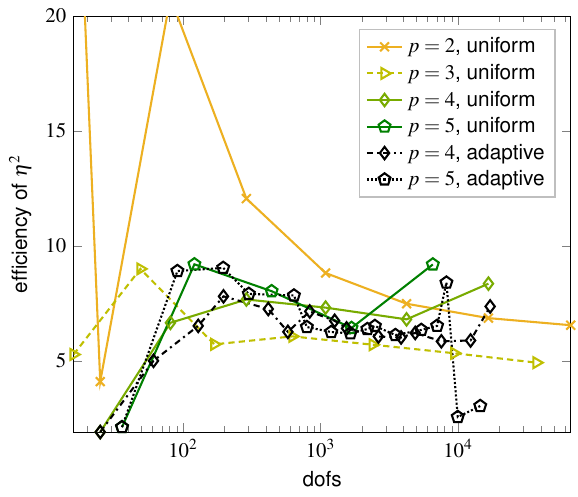}
            \caption[]%
            {{\small }}    
            \label{fig:V_H_eff}
        \end{subfigure}
        \caption[]
        {\small (a) Eigenvalue error and (b) efficiency for plate vibration on square domain using uniform $h$-refinement ($p = 2, \dots, 5$) and adaptive $h$-refinement for $p = 4,\,5$.} 
        \label{fig:VH}
    \end{figure}
\noindent Results for $h$-refinement are shown in Figure \ref{fig:VH}. We obtain the optimal convergence rates of the eigenvalue error as depicted in Figure \ref{fig:V_H_error}. Adaptive refinement is necessary for polynomial degrees $p = 4$ and $p = 5$, since we know from the literature \cite{BlumRannacher1980} that  the regularity of the singularities at the corners of the squared domain with clamped boundary conditions yield a rate of $\approx 2.74$. We barely see any difference for $p=4$. Uniform refinement yields for $p = 2$ a convergence rate of $\mathcal{O}(\text{dofs}^{-1}) \approx \mathcal{O}(h^2)$ and for $p = 3$: $\mathcal{O}(\text{dofs}^{-2})\approx \mathcal{O}(h^4)$. For $p = 4$ and $p = 5$, adaptive refinement yields $\mathcal{O}(\text{dofs}^{-3}) $ and
$\mathcal{O}(\text{dofs}^{-4})$ respectively. Additionally we observe in Figure \ref{fig:V_H_eff} that the equilibrated estimator is efficient for polynomial degrees $p = 2,\dots,5$.
   \begin{figure}[H]
    \centering
    \includegraphics[width=0.475\textwidth]{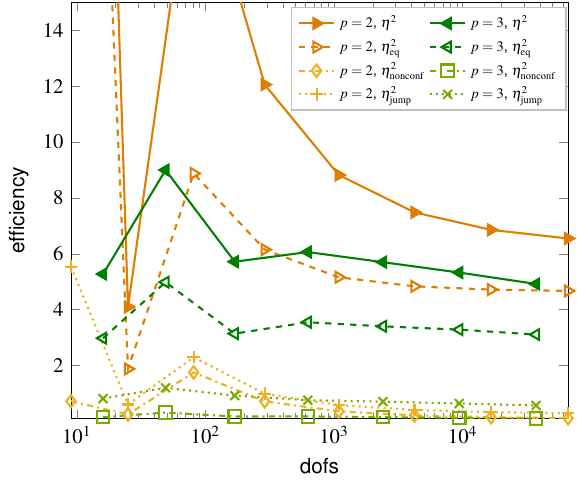}
    \caption{Efficiency of the locally constructed equilibrated estimator and its parts for plate vibration on square domain using uniform $h$-refinement for $p = 2$ and $p = 3$.}
    \label{fig:V_H_23}
\end{figure}
\noindent For polynomial degrees $p = 2$ and $p = 3$, Figure \ref{fig:V_H_23} displays the efficiency contributions of the squared estimator parts. Again the equilibrated estimator part seems to be dominating.
\subsection{Buckling on L-shaped domain}\label{section:8.2}
Let $\Omega \coloneqq (-1,1)^2\backslash ([0,1)\times (-1,0])$ be the L-shaped domain. We solved the biharmonic eigenvalue problem for plate buckling with the first computed
eigenvalue taken as the reference value $\lambda_1 \approx 32.13269465$, using the aforementioned adaptive finite element loop. 
    \begin{figure}[H]
        \centering
        \begin{subfigure}[b]{0.475\textwidth}
            \centering
            \includegraphics[width=\textwidth]{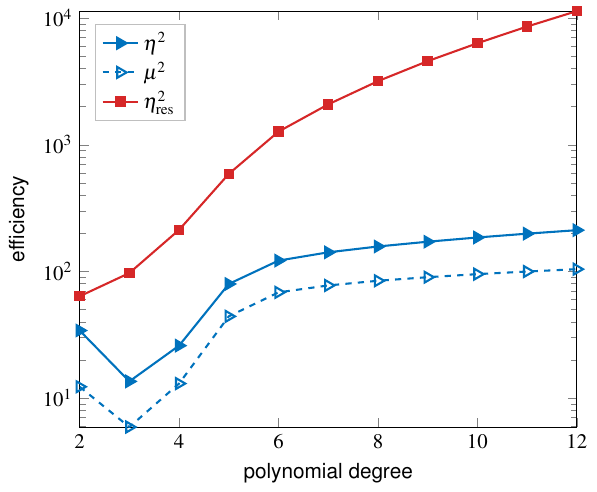}
            \caption[]%
            {{\small }}    
            \label{fig:B_P_res}
        \end{subfigure}
        \hfill
        \begin{subfigure}[b]{0.475\textwidth}  
            \centering 
            \includegraphics[width=\textwidth]{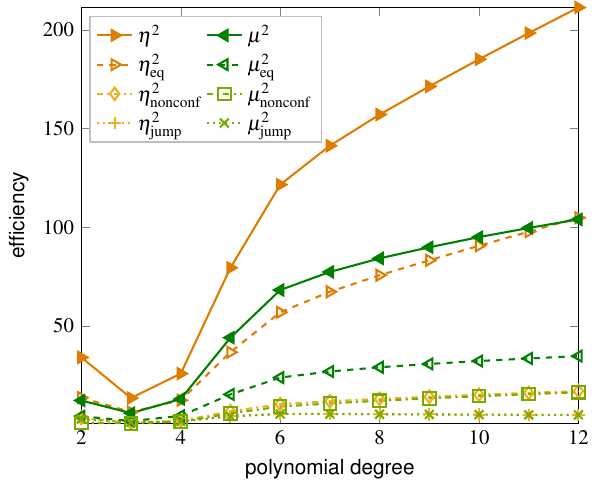}
            \caption[]%
            {{\small }}    
            \label{fig:B_P_parts}
        \end{subfigure}
       \caption[]
        {\small Efficiency of (a) estimators and (b) equilibrated estimator parts for plate buckling on L-shaped domain using $p$-refinement.} 
        \label{fig:BP}
       \end{figure}
\noindent Figure \ref{fig:BP} depicts the efficiency index for $p$-refinement, where the initial mesh consists of $24$ triangles. Similarly to the experiments on the squared domain, both constructions of the equilibrated estimator perform much better than the residual-based estimator, as displayed in Figure \ref{fig:B_P_res}. Taking a closer look at the contributions of the equilibrated estimator parts for both constructions (see Figure \ref{fig:B_P_parts}), we again observe that the equilibrated part dominates. However, the equilibrated part is increasing, which suggests that the estimator is not robust in the polynomial degree.
       \begin{figure}[H]
        \begin{subfigure}[b]{0.475\textwidth}   
            \centering 
            \includegraphics[width=\textwidth]{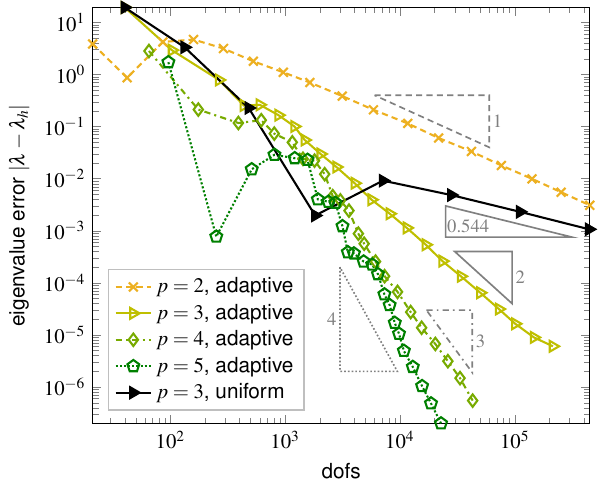}
            \caption[]%
            {{\small}}    
            \label{fig:B_H_error}
        \end{subfigure}
        \hfill
        \begin{subfigure}[b]{0.475\textwidth}   
            \centering 
            \includegraphics[width=\textwidth]{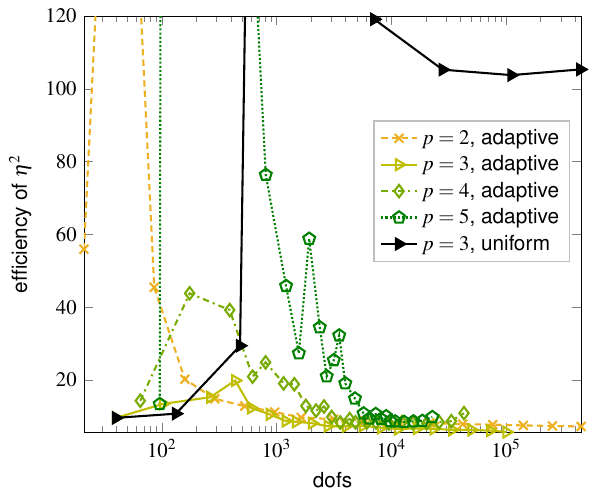}
            \caption[]%
            {{\small }}    
            \label{fig:B_H_eff}
        \end{subfigure}
        \caption[ The average and standard deviation of critical parameters ]
        {\small (a) Eigenvalue error and (b) efficiency for plate buckling on L-shaped domain using adaptive $h$-refinement ($p = 2,\dots,5$) and uniform $h$-refinement for $p = 3$.} 
        \label{fig:BH}
    \end{figure}
\noindent The results for $h$-refinement in Figure \ref{fig:BH} show that we still obtain the optimal convergence rates for adaptive refinement using the equilibrated error estimator (see Figure \ref{fig:B_H_error}). Furthermore, the estimator performs well for polynomial degrees $p = 2,\dots, 5$ (see Figure \ref{fig:B_H_eff}). For uniform refinement for degree $p = 3$ we observe a rate of $z \approx0 .544$, which is the smallest positive root of the characteristic equation $\sin^2(\frac{z 3 \pi}{2}) = z^2 \sin^2(\frac{3\pi}{2})$. This rate coincides with regularity results for the L-shaped domain known from the literature \cite{BlumRannacher1980}.
\begin{figure}[H]
    \centering
    \includegraphics[width=0.475\textwidth]{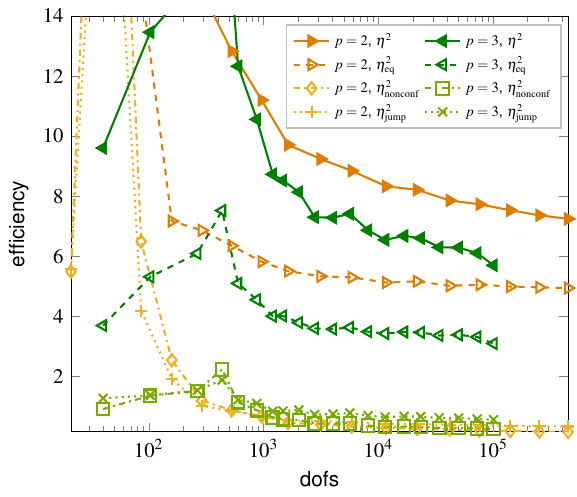}
    \caption{Efficiency of the locally constructed equilibrated estimator and its parts for plate buckling on L-shaped domain using adaptive refinement for $p = 2$ and $p = 3$.} 
    \label{fig:B_H_23}
\end{figure}
\noindent The efficiency contributions of the estimator parts for polynomial degrees $p = 2$ and $p = 3$ are presented in the efficiency plot of Figure \ref{fig:B_H_23}. As in the previous experiments the equilibrated estimator part contributes more to the total estimator than the squared nonconforming and jump parts, $\left(\estnonconf\right)^2$ and $\left(\estjump\right)^2$.
\section{Use of AI statement}
The final version of the paper has been reviewed with Claude Fable 5.2. All changes based on the report were checked and incorporated manually. The authors take full responsibility for the content of the paper.
\bibliographystyle{abbrv}
\bibliography{Literatur}

@article{BraessPechsteinSchoberl2020,
   AUTHOR = {Braess, Dietrich and Pechstein, Astrid S. and Sch\"{o}berl,
              Joachim},
     TITLE = {An equilibration-based a posteriori error bound for the
              biharmonic equation and two finite element methods},
   JOURNAL = {IMA J. Numer. Anal.},
  FJOURNAL = {IMA Journal of Numerical Analysis},
    VOLUME = {40},
      YEAR = {2020},
    NUMBER = {2},
     PAGES = {951--975},
      ISSN = {0272-4979},
   MRCLASS = {65N30 (65N15)},
  MRNUMBER = {4092275},
MRREVIEWER = {Long An Ying},
       DOI = {10.1093/imanum/drz005},
}

@article{BrennerGudiSung2010,
	  AUTHOR = {Brenner, Susanne C. and Gudi, Thirupathi and Sung, Li-yeng},
     TITLE = {An a posteriori error estimator for a quadratic
              {$C^0$}-interior penalty method for the biharmonic problem},
   JOURNAL = {IMA J. Numer. Anal.},
  FJOURNAL = {IMA Journal of Numerical Analysis},
    VOLUME = {30},
      YEAR = {2010},
    NUMBER = {3},
     PAGES = {777--798},
      ISSN = {0272-4979},
   MRCLASS = {65N30 (35J40 65N15)},
  MRNUMBER = {2670114},
MRREVIEWER = {Jeffrey S. Ovall},
       DOI = {10.1093/imanum/drn057},
}

@article{Comodi1989,
     AUTHOR = {Comodi, M. I.},
     TITLE = {The {H}ellan-{H}errmann-{J}ohnson method: some new error
              estimates and postprocessing},
   JOURNAL = {Math. Comp.},
  FJOURNAL = {Mathematics of Computation},
    VOLUME = {52},
      YEAR = {1989},
    NUMBER = {185},
     PAGES = {17--29},
      ISSN = {0025-5718},
   MRCLASS = {65N30 (73C35)},
  MRNUMBER = {946601},
MRREVIEWER = {N. Gass},
       DOI = {10.2307/2008650},
}

@incollection {BrennerMonkSun2015,
    AUTHOR = {Brenner, Susanne C. and Monk, Peter and Sun, Jiguang},
     TITLE = {{$C^0$} interior penalty {G}alerkin method for biharmonic
              eigenvalue problems},
 BOOKTITLE = {Spectral and high order methods for partial differential
              equations---{ICOSAHOM} 2014},
    SERIES = {Lect. Notes Comput. Sci. Eng.},
    VOLUME = {106},
     PAGES = {3--15},
 PUBLISHER = {Springer, Cham},
      YEAR = {2015},
   MRCLASS = {65N25 (65N30)},
  MRNUMBER = {3630795},
       DOI = {10.1007/978-3-319-19800-2},
}

@article{HaoYidu,
AUTHOR = {Li, Hao and Yang, Yidu},
     TITLE = {{$C^0{\rm IPG}$} adaptive algorithms for the biharmonic
              eigenvalue problem},
   JOURNAL = {Numer. Algorithms},
  FJOURNAL = {Numerical Algorithms},
    VOLUME = {78},
      YEAR = {2018},
    NUMBER = {2},
     PAGES = {553--567},
      ISSN = {1017-1398},
   MRCLASS = {65N25 (65N30)},
  MRNUMBER = {3803359},
MRREVIEWER = {Alexander A. Gavrikov},
       DOI = {10.1007/s11075-017-0388-8},
}

@incollection {Brenner2012,
    AUTHOR = {Brenner, Susanne C.},
     TITLE = {{$C^0$} interior penalty methods},
 BOOKTITLE = {Frontiers in numerical analysis---{D}urham 2010},
    SERIES = {Lect. Notes Comput. Sci. Eng.},
    VOLUME = {85},
     PAGES = {79--147},
 PUBLISHER = {Springer, Heidelberg},
      YEAR = {2012},
   MRCLASS = {65N30 (65N15)},
  MRNUMBER = {3051409},
MRREVIEWER = {H. P. Dikshit},
       DOI = {10.1007/978-3-642-23914-4\_2},
}

@article{Boffi2010,
	AUTHOR = {Boffi, Daniele},
     TITLE = {Finite element approximation of eigenvalue problems},
   JOURNAL = {Acta Numer.},
  FJOURNAL = {Acta Numerica},
    VOLUME = {19},
      YEAR = {2010},
     PAGES = {1--120},
      ISSN = {0962-4929},
   MRCLASS = {65N30 (65N25)},
  MRNUMBER = {2652780},
MRREVIEWER = {Srinivasan Kesavan},
       DOI = {10.1017/S0962492910000012},
}

@article{BrennerSung2005,
  AUTHOR = {Brenner, Susanne C. and Sung, Li-Yeng},
     TITLE = {{$C^0$} interior penalty methods for fourth order elliptic
              boundary value problems on polygonal domains},
   JOURNAL = {J. Sci. Comput.},
  FJOURNAL = {Journal of Scientific Computing},
    VOLUME = {22/23},
      YEAR = {2005},
     PAGES = {83--118},
      ISSN = {0885-7474},
   MRCLASS = {65N30},
  MRNUMBER = {2142191},
       DOI = {10.1007/s10915-004-4135-7},
}

@article {BraessHoppeLinsenmann2018,
    AUTHOR = {Braess, Dietrich and Hoppe, R. H. W. and Linsenmann,
              Christopher},
     TITLE = {A two-energies principle for the biharmonic equation and an
              {\it a posteriori} error estimator for an interior penalty
              discontinuous {G}alerkin approximation},
   JOURNAL = {ESAIM Math. Model. Numer. Anal.},
  FJOURNAL = {ESAIM. Mathematical Modelling and Numerical Analysis},
    VOLUME = {52},
      YEAR = {2018},
    NUMBER = {6},
     PAGES = {2479--2504},
      ISSN = {0764-583X},
   MRCLASS = {65N30 (35J35 35J40 65N15 65N50)},
  MRNUMBER = {3911627},
MRREVIEWER = {Adair R. Aguiar},
       DOI = {10.1051/m2an/2016074},
}

@incollection {BabuskaOsborn1991,
    AUTHOR = {Babu\v{s}ka, I. and Osborn, J.},
     TITLE = {Eigenvalue problems},
 BOOKTITLE = {Handbook of numerical analysis, {V}ol. {II}},
    SERIES = {Handb. Numer. Anal., II},
     PAGES = {641--787},
 PUBLISHER = {North-Holland, Amsterdam},
      YEAR = {1991},
   MRCLASS = {65-02 (65N25 65N30)},
  MRNUMBER = {1115240},
}

@article {JiSunYang2014,
    AUTHOR = {Ji, Xia and Sun, Jiguang and Yang, Yang},
     TITLE = {Optimal penalty parameter for {$C^0$} {IPDG}},
   JOURNAL = {Appl. Math. Lett.},
  FJOURNAL = {Applied Mathematics Letters. An International Journal of Rapid
              Publication},
    VOLUME = {37},
      YEAR = {2014},
     PAGES = {112--117},
      ISSN = {0893-9659},
   MRCLASS = {65N30 (35J40)},
  MRNUMBER = {3231737},
       DOI = {10.1016/j.aml.2014.06.001},
}

@article {Dorfler1996,
    AUTHOR = {D\"{o}rfler, Willy},
     TITLE = {A convergent adaptive algorithm for {P}oisson's equation},
   JOURNAL = {SIAM J. Numer. Anal.},
  FJOURNAL = {SIAM Journal on Numerical Analysis},
    VOLUME = {33},
      YEAR = {1996},
    NUMBER = {3},
     PAGES = {1106--1124},
      ISSN = {0036-1429},
   MRCLASS = {65N50 (65N55)},
  MRNUMBER = {1393904},
MRREVIEWER = {S. F. McCormick},
       DOI = {10.1137/0733054},
}

@article {PechsteinSchoberl2011,
    AUTHOR = {Pechstein, Astrid and Sch\"{o}berl, Joachim},
     TITLE = {Tangential-displacement and normal-normal-stress continuous
              mixed finite elements for elasticity},
   JOURNAL = {Math. Models Methods Appl. Sci.},
  FJOURNAL = {Mathematical Models and Methods in Applied Sciences},
    VOLUME = {21},
      YEAR = {2011},
    NUMBER = {8},
     PAGES = {1761--1782},
      ISSN = {0218-2025},
   MRCLASS = {65N30 (35Q74 74B05 74S05)},
  MRNUMBER = {2826472},
MRREVIEWER = {Luca Formaggia},
       DOI = {10.1142/S0218202511005568},
}

@article {BlumRannacher1980,
    AUTHOR = {Blum, H. and Rannacher, R.},
     TITLE = {On the boundary value problem of the biharmonic operator on
              domains with angular corners},
   JOURNAL = {Math. Methods Appl. Sci.},
  FJOURNAL = {Mathematical Methods in the Applied Sciences},
    VOLUME = {2},
      YEAR = {1980},
    NUMBER = {4},
     PAGES = {556--581},
      ISSN = {0170-4214},
   MRCLASS = {35D10 (31A30 35J40)},
  MRNUMBER = {595625},
MRREVIEWER = {G. Wildenhain},
       DOI = {10.1002/mma.1670020416},
}

@article {EngelGarikipatiHughesLarson2002,
    AUTHOR = {Engel, G. and Garikipati, K. and Hughes, T. J. R. and Larson,
              M. G. and Mazzei, L. and Taylor, R. L.},
     TITLE = {Continuous/discontinuous finite element approximations of
              fourth-order elliptic problems in structural and continuum
              mechanics with applications to thin beams and plates, and
              strain gradient elasticity},
   JOURNAL = {Comput. Methods Appl. Mech. Engrg.},
  FJOURNAL = {Computer Methods in Applied Mechanics and Engineering},
    VOLUME = {191},
      YEAR = {2002},
    NUMBER = {34},
     PAGES = {3669--3750},
      ISSN = {0045-7825,1879-2138},
   MRCLASS = {74S05 (65N30)},
  MRNUMBER = {1915664},
MRREVIEWER = {Carsten\ Carstensen},
       DOI = {10.1016/S0045-7825(02)00286-4},
}

@article {ArnoldBrezzi1985,
    AUTHOR = {Arnold, D. N. and Brezzi, F.},
     TITLE = {Mixed and nonconforming finite element methods:
              implementation, postprocessing and error estimates},
   JOURNAL = {RAIRO Mod\'{e}l. Math. Anal. Num\'{e}r.},
  FJOURNAL = {RAIRO Mod\'{e}lisation Math\'{e}matique et Analyse
              Num\'{e}rique},
    VOLUME = {19},
      YEAR = {1985},
    NUMBER = {1},
     PAGES = {7--32},
      ISSN = {0764-583X,1290-3841},
   MRCLASS = {65N30},
  MRNUMBER = {813687},
       DOI = {10.1051/m2an/1985190100071},
       URL = {https://doi.org/10.1051/m2an/1985190100071},
}

@article {Baker1977,
    AUTHOR = {Baker, Garth A.},
     TITLE = {Finite element methods for elliptic equations using
              nonconforming elements},
   JOURNAL = {Math. Comp.},
  FJOURNAL = {Mathematics of Computation},
    VOLUME = {31},
      YEAR = {1977},
    NUMBER = {137},
     PAGES = {45--59},
      ISSN = {0025-5718,1088-6842},
   MRCLASS = {65N30},
  MRNUMBER = {431742},
MRREVIEWER = {Reinhard\ Scholz},
       DOI = {10.2307/2005779},
       URL = {https://doi.org/10.2307/2005779},
}

@article {FraunholzHoppePeter2015,
    AUTHOR = {Fraunholz, Thomas and Hoppe, Ronald H. W. and Peter, Malte},
     TITLE = {Convergence analysis of an adaptive interior penalty
              discontinuous {G}alerkin method for the biharmonic problem},
   JOURNAL = {J. Numer. Math.},
  FJOURNAL = {Journal of Numerical Mathematics},
    VOLUME = {23},
      YEAR = {2015},
    NUMBER = {4},
     PAGES = {317--330},
      ISSN = {1570-2820,1569-3953},
   MRCLASS = {65N30 (35J40 65N12 65N15)},
  MRNUMBER = {3433030},
MRREVIEWER = {J\'{a}nos\ Kar\'{a}tson},
       DOI = {10.1515/jnma-2015-0021},
       URL = {https://doi.org/10.1515/jnma-2015-0021},
}

@article {PragerSynge1947,
    AUTHOR = {Prager, W. and Synge, J. L.},
     TITLE = {Approximations in elasticity based on the concept of function
              space},
   JOURNAL = {Quart. Appl. Math.},
  FJOURNAL = {Quarterly of Applied Mathematics},
    VOLUME = {5},
      YEAR = {1947},
     PAGES = {241--269},
      ISSN = {0033-569X,1552-4485},
   MRCLASS = {73.2X},
  MRNUMBER = {25902},
MRREVIEWER = {E.\ Reissner},
       DOI = {10.1090/qam/25902},
       URL = {https://doi.org/10.1090/qam/25902},
}

@article {BraessPillweinSchoberl2009,
    AUTHOR = {Braess, Dietrich and Pillwein, Veronika and Sch\"{o}berl,
              Joachim},
     TITLE = {Equilibrated residual error estimates are {$p$}-robust},
   JOURNAL = {Comput. Methods Appl. Mech. Engrg.},
  FJOURNAL = {Computer Methods in Applied Mechanics and Engineering},
    VOLUME = {198},
      YEAR = {2009},
    NUMBER = {13-14},
     PAGES = {1189--1197},
      ISSN = {0045-7825,1879-2138},
   MRCLASS = {65N15 (65N30)},
  MRNUMBER = {2500243},
MRREVIEWER = {Mohammad\ Asadzadeh},
       DOI = {10.1016/j.cma.2008.12.010},
       URL = {https://doi.org/10.1016/j.cma.2008.12.010},
}

@article {BraessSchoberl2008,
    AUTHOR = {Braess, Dietrich and Sch\"{o}berl, Joachim},
     TITLE = {Equilibrated residual error estimator for edge elements},
   JOURNAL = {Math. Comp.},
  FJOURNAL = {Mathematics of Computation},
    VOLUME = {77},
      YEAR = {2008},
    NUMBER = {262},
     PAGES = {651--672},
      ISSN = {0025-5718,1088-6842},
   MRCLASS = {65N30 (78M10)},
  MRNUMBER = {2373174},
MRREVIEWER = {Dalibor\ Luk\'{a}\v{s}},
       DOI = {10.1090/S0025-5718-07-02080-7},
       URL = {https://doi.org/10.1090/S0025-5718-07-02080-7},
}

@article {ErnVohralik2015,
    AUTHOR = {Ern, Alexandre and Vohral\'{\i}k, Martin},
     TITLE = {Polynomial-degree-robust a posteriori estimates in a unified
              setting for conforming, nonconforming, discontinuous
              {G}alerkin, and mixed discretizations},
   JOURNAL = {SIAM J. Numer. Anal.},
  FJOURNAL = {SIAM Journal on Numerical Analysis},
    VOLUME = {53},
      YEAR = {2015},
    NUMBER = {2},
     PAGES = {1058--1081},
      ISSN = {0036-1429,1095-7170},
   MRCLASS = {65N30 (65N15)},
  MRNUMBER = {3335498},
MRREVIEWER = {Dominic\ Breit},
       DOI = {10.1137/130950100},
       URL = {https://doi.org/10.1137/130950100},
}

@software{fem4mat,
  author       = {Gedicke, Joscha},
  title        = {fem4mat: A Finite Element Toolbox for {MATLAB}},
  month        = nov,
  year         = 2026,
  publisher    = {Zenodo},
  version      = {v1.0.0},
  doi          = {10.5281/zenodo.23810423},
  url          = {https://doi.org/10.5281/zenodo.23810423},
}

@misc{DongMascottoSutton2021,
      title={Residual-based a posteriori error estimates for $hp$-discontinuous {G}alerkin discretisations of the biharmonic problem}, 
      author={Zhaonan Dong and Lorenzo Mascotto and Oliver J. Sutton},
      year={2021},
      eprint={2009.14140},
      archivePrefix={arXiv},
      primaryClass={math.NA},
      url={https://arxiv.org/abs/2009.14140}, 
}

@article{ArgyrisFriedScharpf1968,
   author={Argyris, J. H. and Fried, I. and Scharpf, D. W.}, 
   title={The {TUBA} Family of Plate Elements for the Matrix Displacement Method}, 
   volume={72}, 
   DOI={10.1017/S000192400008489X}, 
   number={692}, 
   journal={The Aeronautical Journal}, 
   year={1968}, 
   pages={701–709}
 }

@book {Ciarlet1978,
    AUTHOR = {Ciarlet, Philippe G.},
     TITLE = {The finite element method for elliptic problems},
    SERIES = {Studies in Mathematics and its Applications},
    VOLUME = {Vol. 4},
 PUBLISHER = {North-Holland Publishing Co., Amsterdam-New York-Oxford},
      YEAR = {1978},
     PAGES = {xix+530},
      ISBN = {0-444-85028-7}
}
\end{document}